\documentclass[11pt,a4paper,reqno,oneside]{amsart}
\usepackage[T1]{fontenc}
\usepackage{lmodern}
\usepackage{amsmath,amssymb,booktabs,microtype}
\usepackage[width=164mm,height=239mm,headsep=6mm,footskip=11mm]{geometry}
\usepackage{xcolor}
\definecolor{ink}{HTML}{1C445E}
\usepackage[colorlinks=true,linkcolor=ink,citecolor=ink,urlcolor=ink,
  pdfauthor={Xu Song and Wei Xiong},
  bookmarksnumbered=true,pdfdisplaydoctitle=true,
  pdftitle={Artin-Schreier reduced degrees of exceptional polynomials}]{hyperref}
\usepackage{bookmark}
\newtheorem{theorem}{Theorem}[section]
\newtheorem{lemma}[theorem]{Lemma}
\newtheorem{proposition}[theorem]{Proposition}
\newtheorem{corollary}[theorem]{Corollary}
\theoremstyle{remark}
\newtheorem{remark}[theorem]{Remark}
\numberwithin{equation}{section}
\newcommand{\F}{\mathbb F}
\newcommand{\A}{\mathbb A}
\newcommand{\PP}{\mathbb P}
\newcommand{\Q}{\mathbb Q}
\newcommand{\C}{\mathbb C}
\newcommand{\Fp}{\F_p}

\newcommand{\kb}{\overline{k}}
\newcommand{\AS}{\wp}
\newcommand{\LL}{\mathcal L}
\newcommand{\mult}{^{\times}}
\DeclareMathOperator{\Tr}{Tr}
\DeclareMathOperator{\GL}{GL}
\DeclareMathOperator{\Ind}{Ind}
\DeclareMathOperator{\Sw}{Sw}
\DeclareMathOperator{\Hom}{Hom}
\newcommand{\doi}[1]{\href{https://doi.org/#1}{\textup{doi:\,#1}}}
\newcommand{\arx}[1]{\href{https://arxiv.org/abs/#1}{\textup{arXiv:\,#1}}}
\begin{document}

\title[Reduced degrees and a conjecture of Wan]{Artin--Schreier reduced degrees of exceptional \\ polynomials and a conjecture of Wan}
\author{Xu Song}
\address{School of Mathematical Sciences, Hebei Normal University, Shijiazhuang, Hebei 050024, China}
\email{songx@hebtu.edu.cn}
\author{Wei Xiong}
\address{School of Mathematics, Hunan University, Changsha, Hunan 410082, China.}
\email{weixiong@amss.ac.cn}
\date{14 December 2026}
\begin{abstract}
Let $\F_q$ be a finite field with  $q$ elements and characteristic $p\ge5$. We determine the degrees $1<r<p$
that occur after reducing exceptional polynomials modulo constants and
Artin--Schreier differences. They are precisely the integers in this range
coprime to $q-1$, together with $p-d$ for $1<d<p-1$ dividing $p-1$.
Consequently, if $\deg f=r>1$, $\gcd(r,q-1)>1$ and $p\geq 2r$, then
$f+h^p-h$ is nonexceptional for every $h\in k[x]$. This proves a conjecture of Wan on non-exceptional polynomials with a sharp uniform bound. For fixed $f$ of degree
between $2$ and $p-1$, we give an explicit criterion for the existence
of an exceptional $f+h^p-h$. The key step is to show that a polynomial
with primitive affine arithmetic monodromy and nonzero constant derivative
is additive up to a constant.
\end{abstract}
\maketitle
\vspace{-1.45\baselineskip}
\enlargethispage{1.7\baselineskip}

\section{Introduction}\label{sec:intro}

Let $k=\F_q$ be a finite field with $q$ elements and  characteristic $p$, and write $k_j=\F_{q^j}$ for $j\ge1$.
A polynomial $P\in k[x]$ is \emph{exceptional over $k$} if it permutes
$k_j$ for infinitely many $j$. For nonconstant $P$ this is equivalent to
requiring that the only absolutely irreducible factors of $P(x)-P(y)$ in
$k[x,y]$ be scalar multiples of $x-y$~\cite[Theorem~8.4.4]{Z}.
Cohen~\cite[Theorem~5]{Cohen70} proved that this factor condition implies
bijectivity on $k$. With our definition, bijectivity on $k$ follows at
once, since a collision over $k$ persists over every extension.

The famous Carlitz--Wan conjecture asserts that every exceptional polynomial over \(\F_q\) is of degree coprime to \(q-1\) (\cite{Cav, Wan93}).
Fried, Guralnick and Saxl proved this  for \(p>3\) using the classification of finite simple groups  \cite{FGS}, and
Lenstra proved it in all characteristics \cite{CF}. Further proofs are due to Ding, Xiong and
Zhang~\cite{DXZ} and to Hu and Zhang~\cite{HZ}.

Wan proposes two conjectures on permutation polynomials  in his recent work on higher Kloosterman sums
\cite[p.~14, Conjectures~6.5 and~6.6]{WanK}. Suppose $\gcd(r,q-1)>1$
and $p$ is sufficiently large compared to $r$. For every $f\in k[x]$ of
degree $r$ and every $h\in k[x]$, Wan predicts that $f+h^p-h$ fails to
permute $k$ (his Conjecture~6.5). His weaker Conjecture~6.6 predicts that
the same polynomial fails to be exceptional over $k$.

Adding $h^p-h$ can raise the ordinary degree arbitrarily. To retain information about $r$, put $\AS(h)=h^p-h$
and consider the additive quotient
\[
                  k[x]\big/\bigl(k+\AS(k[x])\bigr).
\]
Each class has a unique representative supported on positive exponents
prime to $p$ (Section~\ref{sec:red}). For $P\in k[x]$, write $\rho(P)$ for
this representative. The degree $\delta(P)$ of $\rho(P)$ is called  the \emph{Artin--Schreier
reduced degree} of $P$ (or simply the \emph{reduced degree} of $P$), with $\delta(P)=0$ if $\rho(P)=0$.

Using the work of Fried, Guralnick and Saxl \cite{FGS}, we can show:
\begin{theorem}\label{thm:main}
Assume $p\ge5$. Then the integers $1<r<p$ occurring as reduced degrees of
exceptional polynomials over $k$ form the set
\[
 \{\,r:1<r<p,\ \gcd(r,q-1)=1\,\}
 \ \cup\
 \{\,p-d:d\mid p-1,\ 1<d<p-1\,\}.
\]
\end{theorem}

As a consequence of the above result, we have:
\begin{corollary}[Wan's Conjecture 6.6]\label{cor:wan}
Assume $f\in k[x]$ is of degree $r>1$ with $\gcd(r,q-1)>1$.
If $p\geq 2r$, then $f+h^p-h$ is nonexceptional over $k$ for every $h\in k[x]$.
\end{corollary}

\begin{proof}
Since $p>2r-1\ge3$, we have $p\ge5$ and $r<(p+1)/2<p$.
Thus $\rho(f+\AS(h))=f-f(0)$ has degree $r$.
Every proper divisor $d$ of $p-1$ satisfies $d\le(p-1)/2$. Thus the second
set in Theorem~\ref{thm:main} contains no such $r$, and the gcd hypothesis
excludes the first set.
\end{proof}

\begin{remark}
(i) An example of Ding (see Proposition \ref{prop:ding}) shows that the above bound $p\geq 2r$ is optimal.

(ii) In our companion paper~\cite[Theorem~1.1]{SX}, we prove Conjecture~6.6 for
$p\ge 2(r-1)^2+1$ without using the work of \cite{FGS} (hence without the classification of finite simple groups).
\end{remark}

For fixed $f$, the next corollary reduces the search for $h$ to $q$ choices.
Corollary~\ref{cor:explicit} gives an explicit test for the nonzero choices.

\begin{corollary}\label{cor:linear}
Suppose $p\ge5$ and $1<\deg f<p$ for $f\in k[x]$. Then $f+\AS(h)$ is
exceptional over $k$ for some $h\in k[x]$ if and only if $f(x)+c^p x^p-cx$
is exceptional over $k$ for some $c\in k$. If $\gcd(\deg f,q-1)>1$,
such a $c$ must be nonzero.
\end{corollary}

\subsection*{Relation to exponential sums}
Fix a nontrivial additive character $\psi:\Fp\to\C\mult$. For $E=k_j$,
write $\Tr=\Tr_{E/\Fp}$ and $S_j(f)=\sum_{x\in E}\psi(\Tr(f(x)))$.
For any $f\in E[x]$,
\begin{equation}\label{eq:trace}
 S_j(f)=0
 \quad\Longleftrightarrow\quad
 f+\AS(h)\text{ permutes }E\text{ for some }h\in E[x].
\end{equation}
This is Wan's criterion~\cite[Proposition~6.1]{WanK}, since every function
on $E$ has a polynomial representative of degree less than $|E|$.

Indeed, $\AS(E)=\ker\Tr$ by trace invariance under Frobenius and equality
of cardinalities ($\ker\AS=\Fp$ and $\Tr$ is surjective). Hence a permutation on the right of~\eqref{eq:trace}
gives zero by character orthogonality. Conversely, let $N_t$ count the
$x\in E$ with $\Tr(f(x))=t$. If $S_j(f)=0$, then
$\sum_{t=0}^{p-1}N_t\psi(1)^t=0$. The minimal polynomial
$1+T+\cdots+T^{p-1}$ of $\psi(1)$ over $\Q$ forces $N_t=|E|/p$ for all $t$.
Match each fiber of $\Tr\circ f$ bijectively to the corresponding fiber of
$\Tr$. The resulting permutation $g$ of $E$ satisfies
$g(x)-f(x)\in\ker\Tr$ for every $x$. Solve $\AS(h(x))=g(x)-f(x)$ pointwise
and interpolate to obtain $h\in E[x]$.

Corollary~\ref{cor:wan} omits constants because $f+\AS(h)$ then has
constant trace on every extension. The gcd condition excludes degree one.

At $j=1$, \eqref{eq:trace} identifies Wan's nonvanishing conjecture
\cite[Conjecture~5.8]{WanK} with Conjecture~6.5. The interpolated $h$
can vary with $j$, whereas exceptionality requires one $h\in k[x]$ to work
on infinitely many extensions. Thus Corollary~\ref{cor:wan} leaves the
general ground-field problem open. For $q=p^a$ and $\gcd(r,q-1)>1$, Wan
proves $S_1(f)\ne0$ if $p>r^{4a}$~\cite[Theorem~1.1]{WanN}. He also proves
nonvanishing for $p>r$ and $p-1>2|G|/r$ when the geometric monodromy group
$G$ of $f$ is doubly transitive or contains a transposition
\cite[Theorem~1.2]{WanN}.
Combining~\cite[Corollary~1.3]{SX} with~\eqref{eq:trace} shows that, for
$2\le r<p-2$, at least a proportion $1-1/q$ of the degree-$r$ polynomials
$f\in k[x]$ satisfy $S_j(f)\ne0$ for every $j\ge1$.

\subsection*{Small characteristics}
For $p=2$ the range $1<r<p$ is empty. For $p=3$ the only candidate is
$2$. In fact, reduced degree two is impossible in every odd characteristic.
Over any $E=k_j$, if $g(x)=g(-x)$, choose $t\in\Fp$ distinct from $\Tr(g(0))$.
The solutions of $\Tr(g(x))=t$ occur in pairs $x,-x$, so their number cannot
equal $|E|/p$. Thus $g+\AS(h)$ never permutes $E$. Completing the square
reduces every quadratic to this case, and adding a constant preserves
bijectivity.

\enlargethispage{2.1\baselineskip}
\subsection*{Outline}
After removing Frobenius powers, we isolate the rightmost indecomposable
factor of degree divisible by $p$, if any. Its monodromy is affine by the work of
Fried, Guralnick and Saxl \cite{FGS} (which uses the classification of finite
simple groups). Sections~\ref{sec:aff} and~\ref{sec:descent} suffice for
both corollaries above. Section~\ref{sec:normal} gives the exact degrees
and the criterion for a fixed polynomial.

\section{Reduction and composition}\label{sec:red}

Since $k$ is perfect, subtracting $\AS(a^{1/p}x^i)$ replaces $ax^{pi}$
by $a^{1/p}x^i$. Iterate, collect like terms and discard the constant.
The result is unique. Indeed, the leading degree of a nonzero difference
of reduced representatives is prime to $p$, whereas every nonconstant
element of $k+\AS(k[x])$ has degree divisible by $p$.

Substitution preserves $k+\AS(k[x])$, and $P^p-P=\AS(P)$. Thus for $A,W,P\in k[x]$,
\begin{equation}\label{eq:comp}
 \rho(A\circ W)=\rho\bigl(\rho(A)\circ W\bigr),
 \qquad \rho(P^p)=\rho(P).
\end{equation}

\begin{lemma}\label{lem:comp}
Let $d=\delta(A)\ge1$ and $n=\deg W\ge1$.
If $p\nmid n$, then $\delta(A\circ W)=dn$.
If $W'\ne0$ and $d\ge2$, then
\begin{equation}\label{eq:der}
              \delta(A\circ W)=(d-1)n+\deg W'+1.
\end{equation}
\end{lemma}

\begin{proof}
Set $R=\rho(A)$. If $p\nmid n$, the leading exponent $dn$ of $R(W)$
is prime to $p$ and survives reduction. For the second assertion,
$(R(W))'=R'(W)W'$ has degree $(d-1)n+\deg W'$ since $p\nmid d$.
Thus the largest exponent of $R(W)$ prime to $p$ is
$b=(d-1)n+\deg W'+1$. Every term of $p$-divisible exponent reduces to
degree at most $dn/p$. Since $d\ge2$, we have $b\ge(d-1)n+1>dn/p$.
Thus the term of degree $b$ survives, proving~\eqref{eq:der}.
\end{proof}

\section{Affine monodromy and the reduced degree}\label{sec:aff}

We call $W$ \emph{separable} if $W'\ne0$, equivalently if the extension
$k(x)/k(W(x))$ is separable. A polynomial of degree greater than one is
\emph{indecomposable over $k$} if it is not a composition of two nonlinear
polynomials in $k[x]$.

Suppose that $p\ge5$ and that $W$ is separable, exceptional and
indecomposable over $k$, of degree $n$ divisible by $p$. Let $\Gamma$ and
$G$ be the Galois groups of $W(x)-t$ over $k(t)$ and $\kb(t)$, respectively,
acting on its roots. Here $t$ is transcendental over $k$, and $\kb$ is an
algebraic closure of $k$. The geometric group $G$ is transitive and normal
in the arithmetic group $\Gamma$. On ordered pairs of roots, exceptionality
means that the diagonal is the only $\Gamma$-orbit that is also a single
$G$-orbit~\cite[Lemma~4.1]{GTZ}.

Indecomposability implies that $\Gamma$ acts primitively. Indeed, a
nontrivial block system would give a proper intermediate field between
$k(W(x))$ and $k(x)$. By L\"uroth's theorem this field is rational. The
place at infinity of $k(W(x))$ is totally ramified in $k(x)$, so there is
a unique place above it in the intermediate field, and this place is
rational. Choose a generator $u$ with a simple pole there and no other
poles. Then $u$ is a polynomial in $x$, and $W(x)$ is a polynomial in
$u$, contradicting indecomposability.

By Fried, Guralnick and Saxl~\cite{FGS}, in the arithmetic formulation of
\cite[Theorem~1.1]{GRZ}, we have $n=p^m$ and $\Gamma$ has a normal
elementary abelian subgroup $V$ of order $n$. Indeed the nonaffine case
of degree divisible by $p$ occurs only for $p=2,3$.
Primitivity makes $V$ transitive, hence regular. Identify the roots with
$V=\Fp^m$, acting by translations, and let $A_0$ be the stabilizer of zero.
Then
\begin{equation}\label{eq:aff}
 \Gamma=V\rtimes A_0,\qquad
 G=V\rtimes H,\qquad H=G\cap A_0\trianglelefteq A_0.
\end{equation}
In fact, a permutation commuting with every translation is itself a
translation. Thus $C_\Gamma(V)=V$, and conjugation embeds $A_0$ in
$\GL(V)$. This action is irreducible since the cosets of a proper nonzero
invariant subspace would form a nontrivial block system. Now $G\cap V$ is
$A_0$-stable. If it were trivial, then $[G,V]\subseteq G\cap V$ would give
$G\subseteq C_\Gamma(V)=V$, forcing $G=1$, contrary to transitivity.
Irreducibility of $A_0$ on $V$ now gives $G\cap V=V$.

We first treat the case of a finite geometric branch point. The estimate
uses the fixed-point argument of Guralnick and M\"uller~\cite[p.~434,
proof of Lemma~2.1]{GM}.

\begin{lemma}\label{lem:branch}
Let $p\ge3$ and let $W\in k[x]$ be separable of degree $n=p^m>1$.
Suppose its geometric monodromy group acts by affine transformations of
$\Fp^m$ on the roots of $W(x)-t$. If $\deg W'>0$, then for each $a\in k\mult$,
\[
             \delta(aW)=1+\deg W'
             \ \ge\ 1+\frac{n-n/p}{2}\ \ge\ \frac{p+1}{2}.
\]
\end{lemma}

\begin{proof}
A zero of $W'$ gives a finite branch value. Choose an inertia group $I$
above this value in the geometric Galois closure and take $1\ne\sigma\in I$.
The fixed points of $\sigma$ form either the empty set or a proper affine
subspace, so there are at most $n/p$ of them. Every other cycle has length
at least two. The number $u$ of $I$-orbits is therefore at most
$(n+n/p)/2$.

Over $\kb$ the decomposition group equals inertia. Its orbits correspond
to the distinct points in the fiber, and their sizes are the ramification
indices $e_1,\ldots,e_u$. At each such point $W'$ vanishes to order at
least $e_i-1$. Consequently
\[
             \deg W'\ge\sum_{i=1}^{u}(e_i-1)=n-u\ge(n-n/p)/2.
\]
The largest exponent of $aW$ prime to $p$ is $1+\deg W'$. It exceeds
$n/p$ because $p\ge3$. Thus no term of $p$-divisible exponent can reduce
to it. The last inequality follows from $n\ge p$.
\end{proof}

If $W'\in k\mult$, then $W$ has no finite branch point. In degree $p$ this
forces $W=ax^p+bx+c$. To exclude degrees $p^m$ with $m\ge2$ in
Lemma~\ref{lem:wild}, we use monodromy. Indeed, $x^{p^2}+x^{up}+x$
has derivative $1$ and reduced degree $u$ for $1<u<p$. Guralnick and M\"uller~\cite[Theorem~7.3]{GM} prove that primitive
inertia at infinity forces finite branching in degree different from $p$.
We use arithmetic primitivity in~\eqref{eq:aff}, with no such assumption
on inertia.

\begin{lemma}\label{lem:add}
Let $W\in k[x]$ be separable of degree $p^m>1$. Suppose that its arithmetic
and geometric monodromy groups have the form~\eqref{eq:aff}, where
$V=\Fp^m$ acts by translations, $A_0\le\GL(V)$ acts irreducibly and
$H\trianglelefteq A_0$. If $W'\in k\mult$, then $W-W(0)$ is additive.
In particular, $\delta(aW)\le1$ for every $a\in k\mult$.
\end{lemma}

\begin{proof}
Work over $\kb$. Since $W'$ is a nonzero constant,
$W:\A^1_x\to Y=\A^1_t$ is finite \'etale. Let $Z\to Y$ be its connected
finite \'etale Galois closure. Its group is $G$, and $Z/H=\A^1_x$.
We first show that $H$ fixes a nonzero covector.

On $V^\vee=\Hom_{\Fp}(V,\Fp)$ use the action
$(h\mu)(v)=\mu(h^{-1}v)$. The sizes of the $H$-orbits in
$V^\vee\setminus\{0\}$ sum to $p^m-1$, so some orbit has size $s$ prime
to $p$. Choose $\lambda$ in this orbit and put
\[
       D=\operatorname{Stab}_H(\lambda),\qquad B=V\rtimes D,\qquad U=Z/B.
\]
The map $\pi:U\to Y$ is connected finite \'etale of degree $[G:B]=s$.
We will prove that $U$ is an affine line, which forces $s=1$.

Choose a prime $\ell\ne p$ and a primitive $p$th root of unity
$\zeta\in\overline{\Q}_\ell$. Put $\Lambda=\Q_\ell(\zeta)$.
Since $D$ fixes $\lambda$, the rule $\chi(vd)=\zeta^{\lambda(v)}$ defines
a character of $B$ of order $p$. It gives a rank-one local system $\LL$ on
$U$ via the connected $B$-cover $Z\to U$. This local system is geometrically
nontrivial since the monodromy surjects onto $B$ and $\chi$ is nontrivial.

Under the correspondence between local systems trivialized by $Z\to Y$
and representations of $G$, the sheaf $W_*\Lambda$ corresponds to
$\Ind_H^G\mathbf{1}$, the space of functions $V\to\Lambda$ with action
$(gF)(v)=F(g^{-1}v)$. In the Fourier basis $e_\mu(v)=\zeta^{-\mu(v)}$,
translation by $w$ acts on $e_\mu$ by $\zeta^{\mu(w)}$, and $h\in H$
sends $e_\mu$ to $e_{h\mu}$. In particular $B$ acts on the line
$\Lambda e_\lambda$ by $\chi$. Its $s$ translates are independent basis
lines, so their span is $\Ind_B^G\chi$. The remaining orbits span a
$G$-stable complement. Thus $\pi_*\LL$ is a direct summand of $W_*\Lambda$.

Finite pushforward computes compactly supported cohomology, so
\[
  H_c^1(U,\LL)=H_c^1(Y,\pi_*\LL)
  \ \hookrightarrow\ H_c^1(Y,W_*\Lambda)
  =H_c^1(\A^1_x,\Lambda)=0.
\]
Thus the summand of $H_c^1(Z/\ker\chi,\Lambda)$ corresponding to $\LL$ vanishes.
Also $H_c^0(U,\LL)=0$ since $U$ is connected and nonproper, and
$H_c^2(U,\LL)=0$ by Poincar\'e duality since $\LL^\vee$ has no invariants.

Let $\overline U$ be the smooth projective compactification of $U$, of
genus $g$, and put $b=|\overline U\setminus U|\ge1$.
The Grothendieck--Ogg--Shafarevich formula~\cite[Exp.~X, (7.2)]{SGA}
gives
\begin{equation}\label{eq:gos}
     0=\chi_c(U,\LL)=2-2g-b-
            \sum_{z\in\overline U\setminus U}\Sw_z(\LL).
\end{equation}
Nonnegativity of the Swan conductors gives $g=0$ and $b\le2$. If $b=2$,
both conductors vanish. The cyclic degree-$p$ cover $Z/\ker\chi\to U$
would be tame at both missing points. Tame inertia has no quotient of
order $p$, so the cover would extend to a connected finite \'etale cover
of $\PP^1_{\kb}$, which by Riemann--Hurwitz must have degree one.
Hence $b=1$ and $U\simeq\A^1$. In this coordinate $\pi$ is an \'etale
polynomial of degree $s$. If $s>1$, its derivative has degree $s-1$ since
$p\nmid s$, and must have a zero over $\kb$. Thus $s=1$.

Now $(V^\vee)^H$ contains $\lambda$ and is $A_0$-stable by normality of
$H$. Irreducibility of the dual gives $(V^\vee)^H=V^\vee$, whence $H=1$.
Thus $W$ is geometrically Galois with group $V$. Its deck transformations
fix the unique point over infinity, so each has the form
$x\mapsto\alpha x+\beta$. Their orders are powers of $p$, and $\kb\mult$
has no nontrivial $p$-torsion. Hence $\alpha=1$.

The translation parameters form an $\Fp$-subspace $T\subset\kb$ of size $\deg W$.
The fiber over $W(0)$ is the orbit of $0$, so
\[
            W(x)-W(0)=c\prod_{u\in T}(x-u),\qquad c\in k\mult.
\]
The finite set $T$ lies in a finite extension of $k$. Its subspace
polynomial has only $p$-power exponents~\cite[Theorem~3.52]{LN}.
Hence $W-W(0)$ is additive and $\delta(aW)\le1$.
\end{proof}

\section{Descent on the ordinary degree}\label{sec:descent}

If $P=A\circ W$ permutes $k_j$, then $W$ is injective and $A$ is
surjective on the finite set $k_j$. Both are therefore bijective. In
particular, every factor over $k$ of an exceptional polynomial is
exceptional.

\begin{lemma}\label{lem:wild}
Let $p\ge5$ and let $P=A\circ W$ be exceptional over $k$, where $W$
is separable and indecomposable over $k$ and $p\mid\deg W$.
If $1<\delta(P)<p$, then $\deg W=p$ and, for some $a\in k\mult$,
\[
           \rho(A)=ax,\qquad \rho(P)=\rho(aW),\qquad
           \delta(P)=1+\deg W'\ge(p+1)/2.
\]
\end{lemma}

\begin{proof}
Put $n=\deg W$ and $d=\delta(A)$. If $d=0$, then~\eqref{eq:comp} gives
$\rho(P)=0$. If $d\ge2$, then~\eqref{eq:der} gives
$\delta(P)\ge n+1\ge p+1$. Thus $\rho(A)=ax$ for some $a\in k\mult$,
and~\eqref{eq:comp} gives $\rho(P)=\rho(aW)$.

Since $W$ is exceptional, \eqref{eq:aff} applies and $n$ is a power of $p$.
Lemma~\ref{lem:add} excludes a constant derivative, so Lemma~\ref{lem:branch} gives
\[
        \delta(P)=1+\deg W'\ge 1+(n-n/p)/2.
\]
If $n\ge p^2$, the right side is at least $1+(p^2-p)/2\ge p$.
Hence $n=p$, giving the result.
\end{proof}

Over $\F_{11}$, the polynomial
$x^{33}=x^3\circ x^{11}$ permutes every extension of odd degree, since
$11^j\equiv-1\pmod3$ for odd $j$. Its right factor $x^{11}$ is inseparable
and $\delta(x^{33})=3<6$. Thus Lemma~\ref{lem:wild} needs separability.
Theorem~\ref{thm:main} allows $3$ since $\gcd(3,10)=1$.

\begin{proposition}\label{prop:descent}
Let $p\ge5$ and let $P\in k[x]$ be exceptional with
$1<r=\delta(P)<p$. Write $P(x)=Q(x)^{p^u}$ with $u\ge0$ and $Q'\ne0$.
At least one of the following holds.
\begin{enumerate}
\item[\textup{(i)}] The reduced representative $\rho(P)$ is exceptional.
\item[\textup{(ii)}] The polynomial $Q$ has a separable exceptional right
factor $W$ of degree $p$ such that, for some $a\in k\mult$,
\[
           \rho(P)=\rho(aW),\qquad r=1+\deg W'\ge(p+1)/2.
\]
\end{enumerate}
If $\gcd(r,q-1)>1$, then \textup{(ii)} holds.
\end{proposition}

\begin{proof}
Such a $Q$ exists by perfection of $k$. Frobenius permutes every $k_j$,
so $Q$ is exceptional, and $\rho(Q)=\rho(P)$ by~\eqref{eq:comp}.
If $p\nmid\deg Q$, then $\deg Q=r<p$, so $\rho(P)=Q-Q(0)$ is exceptional.

Suppose $p\mid\deg Q$. In a decomposition of $Q$ into indecomposable
polynomials over $k$, choose the rightmost factor $W$ whose degree is
divisible by $p$. Write
\[
                   Q=A\circ W\circ B,\qquad p\nmid\deg B,
\]
taking an empty composition to be the identity. All factors are
exceptional and separable, the latter by the chain rule. Put
$s=\delta(A\circ W)$. If $s=0$, then~\eqref{eq:comp} gives
$\rho(Q)=\rho(\rho(A\circ W)\circ B)=0$, contrary to $r>1$.
Thus $s>0$ and Lemma~\ref{lem:comp} gives
\[
                             r=s\deg B.
\]
If $s=1$, then $\rho(A\circ W)=ax$ for some $a\in k\mult$. Since
$\deg B=r<p$, we obtain $\rho(P)=a(B-B(0))$, which is exceptional.
If $s>1$, Lemma~\ref{lem:wild} applied to $A\circ W$ gives
$s\ge(p+1)/2$. As $r<p$, we must have $\deg B=1$. Hence $B$ is
the empty composition and Lemma~\ref{lem:wild} gives \textup{(ii)}.

Finally, in \textup{(i)} the Carlitz--Wan conjecture~\cite{CF} gives
$\gcd(r,q-1)=1$. This proves the last assertion.
\end{proof}

\begin{proof}[Proof of Corollary~\ref{cor:linear}]
Suppose $P=f+\AS(h)$ is exceptional. Then $\rho(P)=f-f(0)$, since
$\deg f<p$. In case \textup{(i)} of Proposition~\ref{prop:descent},
$f$ is exceptional, so take $c=0$. In case \textup{(ii)},
$\rho(aW)=\rho(f)$, whence
\[
                         aW-f=\AS(L)+b
               \qquad (L\in k[x],\ b\in k).
\]
The left side has degree $p$, so $L$ is linear. Absorb its constant term
into $b$. Then $f+\AS(cx)=aW-b$ is exceptional for some $c\in k\mult$.
Conversely take $h=cx$. The Carlitz--Wan theorem excludes $c=0$ when
$\gcd(\deg f,q-1)>1$.
\end{proof}

\section{The degree-\texorpdfstring{$p$}{p} normal form and the classification}\label{sec:normal}

For $d\mid p-1$, put $e=(p-1)/d$ and
\[
                       W_{d,a}(x)=x(x^d-a)^e\qquad(a\in k).
\]
The degree-$p$ classification goes back to Klyachko~\cite{Kly}
(see also \cite[p.~1362]{GRZ} and \cite[\S8]{FGS}). We use only the
necessity of the normal form in~\cite[Theorem~8.4.14]{Z}. Every exceptional
polynomial $W$ of degree $p$ over $k$ has the form
\begin{equation}\label{eq:form}
             W=\mu\circ W_{d,a}\circ\nu,
             \qquad a^{(q-1)/d}\ne1,
\end{equation}
for some such $d,a$ and degree-one $\mu,\nu\in k[x]$. The case $a=0$
gives $W_{d,0}=x^p$. For $a\ne0$ the parameter condition means
$a\notin(k\mult)^d$.

The identity $W_{d,a}(x^e)=(x^p-ax)^e$ places these polynomials in the
classical subadditive family~\cite{C,CM}. Differentiating and using
$ed=p-1$ gives
\begin{equation}\label{eq:diff}
                      W_{d,a}'=-a(x^d-a)^{e-1}.
\end{equation}
If $1<d<p-1$ and $a\ne0$, the two highest terms of $W_{d,a}$ are
$x^p-eax^{p-d}$. Only the leading term has exponent divisible by $p$,
and it reduces to $x$. Thus $\delta(W_{d,a})=p-d$.

\subsection*{Permutation on extensions}
We prove the converse of~\eqref{eq:form} and determine the extension
degrees. Affine maps of degree one and $x^p$ permute every $k_j$. Let $a\in k\mult$.
On a finite extension $E/k$, the polynomial $W_{d,a}$ permutes $E$ if
and only if $a\notin(E\mult)^d$. Indeed, if $y^d=a$, then $y\ne0$ and
$W_{d,a}(y)=W_{d,a}(0)$. Conversely, if $a\notin(E\mult)^d$, consider
a coset $c(E\mult)^e$. For $u\in E\mult$ one has
\[
                  W_{d,a}(cu^e)=cL_c(u)^e,\qquad
                  L_c(u)=c^d u^p-au.
\]
The $\Fp$-linear map $L_c$ is bijective on $E$, since a nonzero kernel
element would give $a=(cu^e)^d$. Every $e$th root of unity belongs to
$\Fp\mult$, so $L_c$ commutes with multiplication by these roots and
permutes their orbits on $E\mult$. Hence $W_{d,a}$ permutes each coset
and fixes zero.

Let $\xi=a^{(q-1)/d}$ and let $t$ be its multiplicative order.
Since $\xi\in k\mult$,
\[
                  a^{(q^j-1)/d}=\xi^{1+q+\cdots+q^{j-1}}=\xi^j .
\]
By cyclicity of $k_j\mult$, $W_{d,a}$ permutes $k_j$ exactly when
$t\nmid j$. The condition in~\eqref{eq:form} gives $t>1$, proving
exceptionality. In particular, if $a$ generates $k\mult$, then $t=d$.

\begin{proof}[Proof of Theorem~\ref{thm:main}]
Suppose $P$ is exceptional with $1<r=\delta(P)<p$. If $\gcd(r,q-1)=1$,
then $r$ belongs to the first set. Otherwise,
Proposition~\ref{prop:descent} gives a separable degree-$p$ factor $W$
with $r=1+\deg W'$. Write $W$ as in~\eqref{eq:form}. Separability forces
$a\ne0$, so $a^{q-1}=1$ and the parameter condition excludes $d=1$.
By the chain rule $\deg W'=\deg W_{d,a}'$. Since $r>1$,
\eqref{eq:diff} implies $e>1$. Thus $1<d<p-1$ and
\[
                        r=1+d(e-1)=p-d.
\]

Conversely, if $1<r<p$ and $\gcd(r,q-1)=1$, take $P=x^r$. Let $v$ be the
multiplicative order of $q$ modulo $r$, which exists since $r<p$.
For $j\equiv1\pmod v$ we have $\gcd(r,q^j-1)=\gcd(r,q-1)=1$, so $P$
permutes $k_j$ for infinitely many $j$. Its reduced degree is $r$.
For $1<d<p-1$ dividing $p-1$, take $W_{d,a}$ with $a$ a generator of
$k\mult$. The extension criterion above gives exceptionality and the
reduced degree is $p-d$.
\end{proof}

\subsection*{A criterion for a fixed polynomial}
For each nonzero $c$ in Corollary~\ref{cor:linear}, the coefficients
of $x^r$ and $x^{r-1}$ in $f$ determine the remaining parameters.

\begin{corollary}\label{cor:explicit}
Let $p\ge5$, let $f(x)=\sum_{i=0}^r f_i x^i\in k[x]$ have degree
$1<r<p$, and put $d=p-r$. Then $f+\AS(h)$ is exceptional for some
$h\in k[x]$ if and only if at least one of the following holds.
\begin{enumerate}
\item[\textup{(i)}] The polynomial $f$ is exceptional over $k$.
\item[\textup{(ii)}] We have $d\mid p-1$ and $1<d<p-1$. For some $c\in k\mult$,
the parameters
\begin{equation}\label{eq:params}
         e=\frac{p-1}{d},\qquad u=\frac{f_{r-1}}{r f_r},\qquad
         b=-\frac{f_r}{e c^p}
\end{equation}
satisfy $b^{(q-1)/d}\ne1$ and
\begin{equation}\label{eq:test}
   f(x)-f(0)=c^p\bigl(W_{d,b}(x+u)-W_{d,b}(u)-x^p\bigr)+cx.
\end{equation}
\end{enumerate}
In \textup{(ii)}, $h=cx$ works. The right side of~\eqref{eq:test} is
$\rho(c^p W_{d,b}(x+u))$.
\end{corollary}

\begin{proof}
By Corollary~\ref{cor:linear} it suffices to consider $h=cx$. For $c=0$
we get \textup{(i)}. Suppose $c\ne0$ and $F=f+\AS(cx)$ is exceptional.
Then $\deg F=p$ and $\deg F'=r-1>0$. As in the proof of
Theorem~\ref{thm:main}, \eqref{eq:form} and~\eqref{eq:diff} force
$1<d<p-1$ and $d=p-r$.

Write $\nu(x)=\beta x+\gamma$ in~\eqref{eq:form}. Since $de=p-1$,
\[
 W_{d,a}(\beta x+\gamma)=\beta^p W_{d,b}(x+u),
 \qquad u=\gamma/\beta,\quad b=a/\beta^d.
\]
Thus $b^{(q-1)/d}=a^{(q-1)/d}\ne1$. Comparing leading coefficients and
subtracting the value at zero gives
\[
           F(x)-F(0)=c^p\bigl(W_{d,b}(x+u)-W_{d,b}(u)\bigr),
\]
which is~\eqref{eq:test}. Here $r\ge(p+1)/2\ge3$. The expansion of
$W_{d,b}(x+u)$ starts with $(x+u)^p-eb(x+u)^r$, and all remaining
terms have degree at most $r-d\le r-2$. Since $(x+u)^p=x^p+u^p$,
we obtain $f_r=-ebc^p$ and $f_{r-1}=ru f_r$, proving~\eqref{eq:params}.

Conversely, \textup{(ii)} gives $f+\AS(cx)$ as an affine transform of the
exceptional polynomial $W_{d,b}$. Reducing $c^p x^p$ to $cx$ proves the
last assertion.
\end{proof}

\subsection*{Examples}
Over $\F_7$, taking $c=1$, $d=3$, $b=3$ and $u=0$ gives
\[
             W_{3,3}(x)=x(x^3-3)^2=x^4+3x+\AS(x).
\]
Thus $x^4+3x$ admits an exceptional translate. For $x^4$ over any
$\F_{7^a}$, case \textup{(i)} of Corollary~\ref{cor:explicit} is excluded
by the Carlitz--Wan theorem. In \textup{(ii)} we would have $d=3$ and
$u=0$. The linear coefficient in~\eqref{eq:test} would give
$c+c^7 b^2=0$, so $z=c^3 b$ would satisfy $z^2=-1$.
But then $z=(z^{-1})^3$, making $b$ a cube, a contradiction. The trace argument in Section~\ref{sec:intro}
also shows directly that $x^4+\AS(h)$ permutes no finite field of characteristic seven.

The two sets in Theorem~\ref{thm:main} can overlap. Over $\Fp$,
$\gcd(p-d,p-1)=\gcd(d-1,p-1)$, so $d=2$ gives the common degree $p-2$
for every $p\ge5$. Table~\ref{tab:primes} also illustrates the dependence
on $q$. For $p=11$, the degree $3$ disappears over $\F_{121}$ since
$3\mid120$ and $11-3$ does not divide $10$.

\begin{table}[htbp]
\caption{Reduced degrees $1<r<p$ over $\Fp$ and $\F_{p^2}$.}\label{tab:primes}
\centering
\renewcommand{\arraystretch}{1.17}
\setlength{\tabcolsep}{9pt}
\begin{tabular}{@{}ccccc@{}}
\toprule
$p$ & $\gcd(r,p-1)=1$ & From $W_{d,a}$ & All over $\Fp$ & All over $\F_{p^2}$\\
\midrule
$5$ & $3$ & $3$ & $3$ & $3$\\
$7$ & $5$ & $4,5$ & $4,5$ & $4,5$\\
$11$ & $3,7,9$ & $6,9$ & $3,6,7,9$ & $6,7,9$\\
$13$ & $5,7,11$ & $7,9,10,11$ & $5,7,9,10,11$ & $5,7,9,10,11$\\
\bottomrule
\end{tabular}
\end{table}

\newpage
\begin{proposition}[Ding's example at equality]\label{prop:ding}
Let $p\ge5$, $q=p^a$, $m=(p-1)/2$ and $r=m+1$. Choose a generator
$b$ of $k\mult$. Then
\[
           W_{m,b}(x)=x(x^m-b)^2=f(x)+\AS(x),\qquad
           f(x)=-2bx^r+(b^2+1)x.
\]
This polynomial $W_{m,b}$ permutes $k_j$ exactly when $m\nmid j$.
At $p=2r-1$, the hypothesis $\gcd(r,q-1)>1$ holds precisely when
$a$ is even or $p\equiv3\pmod4$.
\end{proposition}

\begin{proof}
The identity is the example of Zhiguo Ding recorded in
\cite[Example~6.4]{WanK}. The permutation criterion follows by taking
$d=m$ and $e=2$. Since $p\equiv-1\pmod r$,
\[
             \gcd(r,p^a-1)=
             \begin{cases}
                r,& a\ \text{even},\\
                \gcd(r,2),& a\ \text{odd}.
             \end{cases}
\]
Now $r$ is even exactly when $p\equiv3\pmod4$.
\end{proof}

Hence the strict bound in Corollary~\ref{cor:wan} is sharp over
$\F_{p^a}$ whenever $a$ is even or $p\equiv3\pmod4$. By~\eqref{eq:trace},
$S_j(f)=0$ whenever $m\nmid j$, in particular for $j=1$. Thus
$p\ge2r-1$ would also be insufficient in Conjecture~6.5.

\subsection*{Larger degrees}
For $\deg f\ge p$, reduction may lower $\deg f$. For reduced degrees above
$p$, the factor $B$ in Proposition~\ref{prop:descent} can be nonlinear even
when $s>1$. Over $\F_{11}$, for instance, $W_{5,2}\circ x^3$ permutes $k_j$
for $j\equiv1\pmod{10}$ since $2$ generates $\F_{11}\mult$ and $j$ is odd.
Its reduced representative is $-4x^{18}+5x^3$, of degree $18=6\cdot3$.

\section*{Acknowledgements}
We thank Prof.~Zhiguo Ding and Prof.~Daqing Wan for various suggestions
and stimulating discussions, and we thank Prof.~Ye Tian for his consistent
support and encouragement. Xu Song is also very grateful to Prof.~Genkai
Zhang for his kind hospitality.

Xu Song is partially supported by Doctor Foundation of Hebei Normal
University (No.~L2024B02) and the 111 Center (Grant No.~D26018).
Wei Xiong is partially supported by the National Natural Science
Foundation of China (No.~12571010).

\medskip
\noindent\textbf{Declaration of generative AI and AI-assisted technologies in the writing process}\par
OpenAI's ChatGPT was used in developing the argument and drafting the
manuscript. Anthropic's Claude contributed the draft reports. Responsibility
for the results, citations, and final text rests with the human authors.

\end{document}